\documentclass[11pt]{amsart}
\usepackage[T1]{fontenc}
\usepackage[utf8]{inputenc}
\usepackage[english]{babel}
\usepackage{lmodern,amsmath,amssymb,amsthm,mathtools,microtype,graphicx}
\usepackage{array,booktabs}
\usepackage[a4paper,margin=2.8cm,footskip=26pt]{geometry}
\usepackage{xcolor,tikz,colortbl}
\usetikzlibrary{arrows.meta,positioning,calc}
\newlength{\portraitwidth}
\newlength{\portraitheight}
\usepackage{caption,flafter,needspace,placeins}
\usepackage[hypertexnames=false,hidelinks]{hyperref}
\definecolor{ink}{HTML}{202020}
\definecolor{copper}{HTML}{8A4B3C}
\makeatletter
\let\shapironormalsize\normalsize
\renewcommand{\normalsize}{\shapironormalsize
  \setlength{\abovedisplayskip}{10pt plus 2pt minus 2pt}\setlength{\belowdisplayskip}{10pt plus 2pt minus 2pt}\setlength{\abovedisplayshortskip}{7pt plus 2pt minus 1pt}\setlength{\belowdisplayshortskip}{8pt plus 2pt minus 1pt}\setlength{\jot}{4pt}}
\renewcommand{\section}{\@startsection{section}{1}{\z@}{-20pt plus 4pt minus 2pt}{10pt plus 2pt minus 1pt}{\normalfont\large\bfseries\raggedright}}
\makeatother
\AtBeginDocument{\normalsize}
\allowdisplaybreaks[1]
\begin{document}
\begin{flushleft}
{\fontsize{18}{22}\selectfont\bfseries\color{ink}
\mbox{The Inevitable Classical Orthogonal Polynomials}\par}
\vspace{4pt}
{\fontsize{12.5}{15}\selectfont\color{ink}
More Derivatives, the Same Four Origins\par}
\vspace{11pt}
Kenier Castillo
\end{flushleft}
\vspace{3pt}

The Hermite, Laguerre, Jacobi and Bessel polynomial sequences form
the four families of \emph{classical orthogonal polynomials}. A case
might even be made for five; three is a restricted answer with a remarkably
unrestricted reputation. Each sequence supplies a polynomial solution of
every degree to a linear differential equation of order two with
polynomial coefficients.\footnote{The \emph{degree} of a nonzero
polynomial is the highest power of the variable appearing with a
nonzero coefficient. The \emph{order} of a differential equation
counts the differentiations in its highest derivative.}
The coefficients multiplying the derivatives may depend on the
variable, but they are the same for every polynomial in a given
sequence. Only the constant multiplying the polynomial itself may
vary with the degree. If the coefficients of the derivatives could
also vary with the degree, a different equation could be fitted
to each polynomial. Every polynomial sequence would then have
this property, and the classification problem would lose its point.

The powers $1,x,x^2,\ldots$ also satisfy an equation of order two,
$$
x^2y''(x)+xy'(x)=n^2y(x),
$$
with $y(x)=x^n$, and can be made
orthogonal. In the sense of orthogonality used here, however, the
four classical families are the only possibilities, up to a change of scale
and origin and a choice of normalisation for each polynomial.
What happens if we consider a linear differential equation of order ten, or even a hundred, with polynomial coefficients? A conjecture grew out of a problem posed nearly ninety years ago
and now known as the Bochner--Krall problem. Refined over decades, the conjecture predicted that the same
four sources remain inevitable under a simple rule connecting
neighbouring degrees, built on a pattern already implicit in
the equation of order two. Our recent joint work with Boris Shapiro
proves this conjecture \cite{castilloshapiro}. We shall see that relaxing the
orthogonality requirement makes room for a fifth.

A child's first attempts at the xylophone and Bach's six-part Ricercar
from the \emph{Musical Offering} put the musical alphabet to rather
different uses. With orthogonality retained, the classification allows a comparable increase in
complexity: new equations and families can appear, but none
require a fifth source.

Edward John Routh's paper of 1885 already points the way to all
four families \cite[pp.~245, 249--250, 261]{routh}.
In 1850 Routh and James Clerk Maxwell entered Peterhouse,
one of the colleges of the University of Cambridge.
Maxwell soon moved to Trinity College, from, it was said,
``an anticipation of future rivalry'' \cite[p.~233]{dickson}.
The Mathematical Tripos, however, was a university examination.
In 1854 Routh was \emph{Senior Wrangler}, the highest-ranked
candidate in that examination. Maxwell came second.
He and Routh each won a Smith's Prize \cite{forsyth}.

\begin{figure}[!ht]
\centering
\begin{minipage}[c]{49mm}
\centering
\includegraphics[width=\portraitwidth,height=58.67mm,keepaspectratio]
  {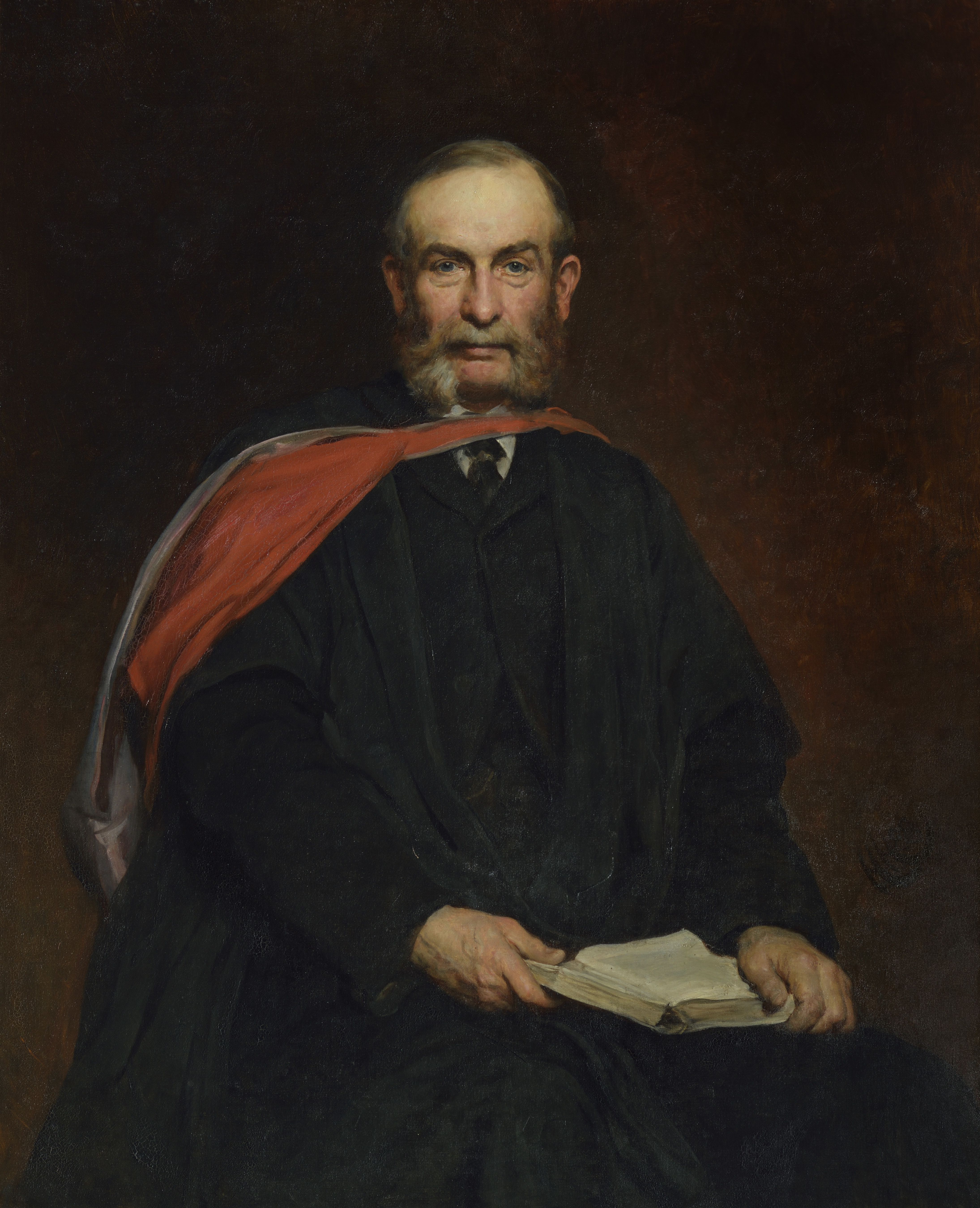}
\end{minipage}\hspace{10mm}%
\begin{minipage}[c]{80mm}
\raggedright
{\small\color{copper}Peterhouse, Cambridge\par}
\vspace{7pt}
\noindent ``a commanding figure in the recent history of English mathematics''\par
\smallskip
\noindent {\small \emph{Nature}, 27 June 1907 \cite{routhobituary}\par}
\end{minipage}
\captionsetup{width=.90\linewidth,justification=raggedright,singlelinecheck=false}
\caption[Edward John Routh by Hubert von Herkomer]{Edward John Routh by Hubert von Herkomer, oil on canvas. By kind permission of the Master and Fellows of Peterhouse.}
\label{fig:routh}
\end{figure}

Engineers know Routh for his work on stability, but our story
concerns a much less celebrated paper. Elected a Fellow of Peterhouse in 1855,
he went on to coach 27 Senior Wranglers \cite[p.~xvii]{forsyth}.
On the last page of his paper on polynomials Routh takes the coefficient
of the second derivative to be one \cite[p.~261, Art.~29]{routh}.
Here is a particular case that calls for rather less preparation than the Tripos:
$$y''(x)-2xy'(x)=-2ny(x).$$
Here $n=0,1,2,\ldots$ is the degree. For $n=0,1,2$, try the first three
Hermite polynomials, $1$, $x$ and $x^2-1/2$. Direct differentiation
checks all three. We can multiply any solution by a nonzero constant,
so we are free to make the coefficient of the highest power of $x$ equal
to one, as in these examples. A polynomial written this way is called
\emph{monic}. This equation has order two and supplies polynomials of every degree. Our first rule
is visible here. The same $1$ and $-2x$ work for every $n$, while the
number $-2n$ varies.

At order two, the equation already lets us choose the polynomials so
that multiplying a member by $x$ involves only that member and its
immediate neighbours. Write $H_n(x)$ for the monic Hermite polynomial of
degree $n$ in our example. Multiplying $H_1(x)=x$ by $x$ gives
$$xH_1(x)=x^2=H_2(x)+\tfrac12 H_0(x).$$
The neighbours of the linear polynomial are the quadratic and the
constant. Routh derived the general relation for his polynomial
families \cite[pp.~251--253, 261]{routh}. For most of this article, our
second rule, the \emph{neighbour rule}, requires the predecessor to
have a nonzero coefficient whenever it exists. With this condition on the predecessor, the neighbour rule is
equivalent to orthogonality. Our emphasis, like Routh's, is on
the rule itself.

Which families can obey both rules, for an equation of any fixed
positive order? One instruction acts through derivatives; the other
connects neighbouring degrees. They must remain compatible throughout
the same infinite family. The difficulty can already be seen with elementary
differentiation.

\section{Routh's central proposition and Bochner's general question}
Routh began with the Legendre equation and considered the more general
form \cite[p.~245, (2)]{routh}
\refstepcounter{equation}\label{eq:routh}
$$(ax^2+bx+c)y''(x)+(fx+g)y'(x)+h(n)y(x)=0.\eqno(\theequation)$$
As in the Hermite example, the coefficients of the derivatives stay the
same from one degree to the next. Only $h(n)$ may change. Routh called the neighbour rule ``the central
proposition'' of his argument \cite[p.~246]{routh}. Write $P_n(x)$ for
the monic member of degree $n$ in the family. In our notation the rule reads
\refstepcounter{equation}\label{eq:neighbour}
$$xP_n(x)=P_{n+1}(x)+b_nP_n(x)+c_nP_{n-1}(x).\eqno(\theequation)$$
Here $b_n$ and $c_n$ are numbers that can depend on the degree.
At degree zero we omit the last term. In the Hermite example above,
$b_1=0$ and $c_1=1/2$. Given two successive polynomials, the rule
gives the next. Routh used it to study degrees and zeros, and obtained
integral orthogonality under suitable conditions \cite[pp.~251--258]{routh}.

He discussed earlier work by Euler, Gauss and Liouville, as well
as Sturm's results on root separation and orthogonality. The recurrence
itself, he suggested, might be new \cite[pp.~246--247]{routh}.

Routh worked out the cases in which the coefficient of $y''(x)$ is
a quadratic with distinct roots, a linear polynomial or a constant.
These three possibilities occur, respectively, in the differential equations
for the Jacobi, Laguerre and Hermite polynomials.

There is a fourth possibility. The two roots of the quadratic can
coincide. Routh worked out the factor his differentiation formula
needs when the roots coincide. In his last sentence he mentions $x^2$
without working out its polynomials \cite[pp.~250, 261]{routh}. Let us take $2x+2$ as the coefficient
of $y'(x)$. Routh's differentiation formula \cite[pp.~249--250]{routh}
then gives the polynomials we now call Bessel \cite[pp.~100--101]{krallfrink}.
In degree two the equation
reads $x^2y''(x)+(2x+2)y'(x)=6y(x)$ \cite[p.~4, Example~1.1(ii)]{shapiro2026}. A quick check by differentiation
shows that $y(x)=x^2+x+1/3$ satisfies it.

\begin{figure}[!ht]
\centering
\begingroup
\begin{tikzpicture}[x=1mm,y=1mm,line cap=round,line join=round,
  font=\small,text=ink]
\path (0,-20)--(154,54);

\begin{scope}[shift={(35,0)},x=25mm,y=16mm]
  \node[font=\small\bfseries,text=copper] at (0,3.2)
    {Legendre: $x^2-\frac13$};
  \fill[copper!23]
    (-1,0)--plot[domain=-1:-.5773502692,samples=45] (\x,{\x*\x-1/3})--cycle;
  \fill[copper!23]
    (.5773502692,0)--plot[domain=.5773502692:1,samples=45] (\x,{\x*\x-1/3})--(1,0)--cycle;
  \fill[ink!15]
    (-.5773502692,0)--plot[domain=-.5773502692:.5773502692,samples=65]
    (\x,{\x*\x-1/3})--cycle;
  \draw[ink!40,line width=.35pt,densely dashed] (-1,0)--(-1,2/3);
  \draw[ink!40,line width=.35pt,densely dashed] (1,0)--(1,2/3);
  \draw[ink,line width=.85pt]
    plot[domain=-1.08:1.08,samples=120] (\x,{\x*\x-1/3});
  \node[font=\scriptsize,text=copper] at (-.86,.17) {$+$};
  \node[font=\scriptsize,text=copper] at (.86,.17) {$+$};
  \node[font=\scriptsize] at (-.24,-.16) {$-$};
  \node[font=\small] at (0,-1.06)
    {$\displaystyle\int_{-1}^{1}\!\left(x^2-\frac13\right)dx=0$};
\end{scope}

\begin{scope}[shift={(116,0)},x=25mm,y=16mm]
  \node[font=\small\bfseries,text=copper] at (0,3.2)
    {Bessel: $x^2+x+\frac13$};
  \fill[copper!23]
    (-1,0)--plot[domain=-1:1,samples=120] (\x,{\x*\x+\x+1/3})--(1,0)--cycle;
  \draw[ink!40,line width=.35pt,densely dashed] (-1,0)--(-1,1/3);
  \draw[ink!40,line width=.35pt,densely dashed] (1,0)--(1,7/3);
  \draw[ink,line width=.85pt]
    plot[domain=-1.08:1.08,samples=120] (\x,{\x*\x+\x+1/3});
  \node[font=\small,text=copper] at (.62,.55) {$+$};
  \fill[copper] (-.5,1/12) circle[radius=.65pt];
  \draw[copper!80,line width=.4pt]
    (-.5,.14)--(-.76,.80)--(-1.03,.80);
  \node[anchor=south west,font=\footnotesize,inner sep=1.5pt]
    at (-1.06,.83) {minimum $\frac1{12}$};
  \node[font=\small] at (0,-1.06)
    {$\displaystyle\int_{-1}^{1}\!\left(x^2+x+\frac13\right)dx=\frac43$};
\end{scope}
\foreach \panel in {35,116}{
  \begin{scope}[shift={(\panel,0)},x=25mm,y=16mm]
    \draw[ink!55,line width=.35pt,-{Stealth[length=1.4mm]}]
      (-1.18,0)--(1.19,0);
    \draw[ink!55,line width=.35pt,-{Stealth[length=1.4mm]}]
      (0,-.47)--(0,2.77);
    \node[anchor=west,font=\footnotesize] at (1.19,0) {$x$};
    \node[anchor=south east,font=\footnotesize] at (-.045,2.72) {$y$};
    \foreach \height in {1,2}{
      \draw[ink!55,line width=.35pt] (-.035,\height)--(.035,\height);
      \node[anchor=east,font=\scriptsize,inner sep=2pt]
        at (-.035,\height) {$\height$};
    }
    \foreach \endpoint in {-1,1}{
      \draw[ink!55,line width=.35pt] (\endpoint,-.035)--(\endpoint,.035);
      \node[anchor=north,font=\footnotesize,inner sep=1pt]
        at (\endpoint,-.49) {$\endpoint$};
    }
    \node[anchor=north,font=\footnotesize,inner sep=1pt] at (0,-.49) {$0$};
  \end{scope}
}

\end{tikzpicture}
\endgroup\space
\captionsetup{width=\linewidth,justification=raggedright,singlelinecheck=false}
\caption{Ordinary integration on $[-1,1]$, on the same scales.
Left: the positive and negative contributions cancel.
Right: the Bessel quadratic stays strictly positive on the real axis;
its minimum is $1/12$.}
\label{fig:legendre-bessel}
\end{figure}
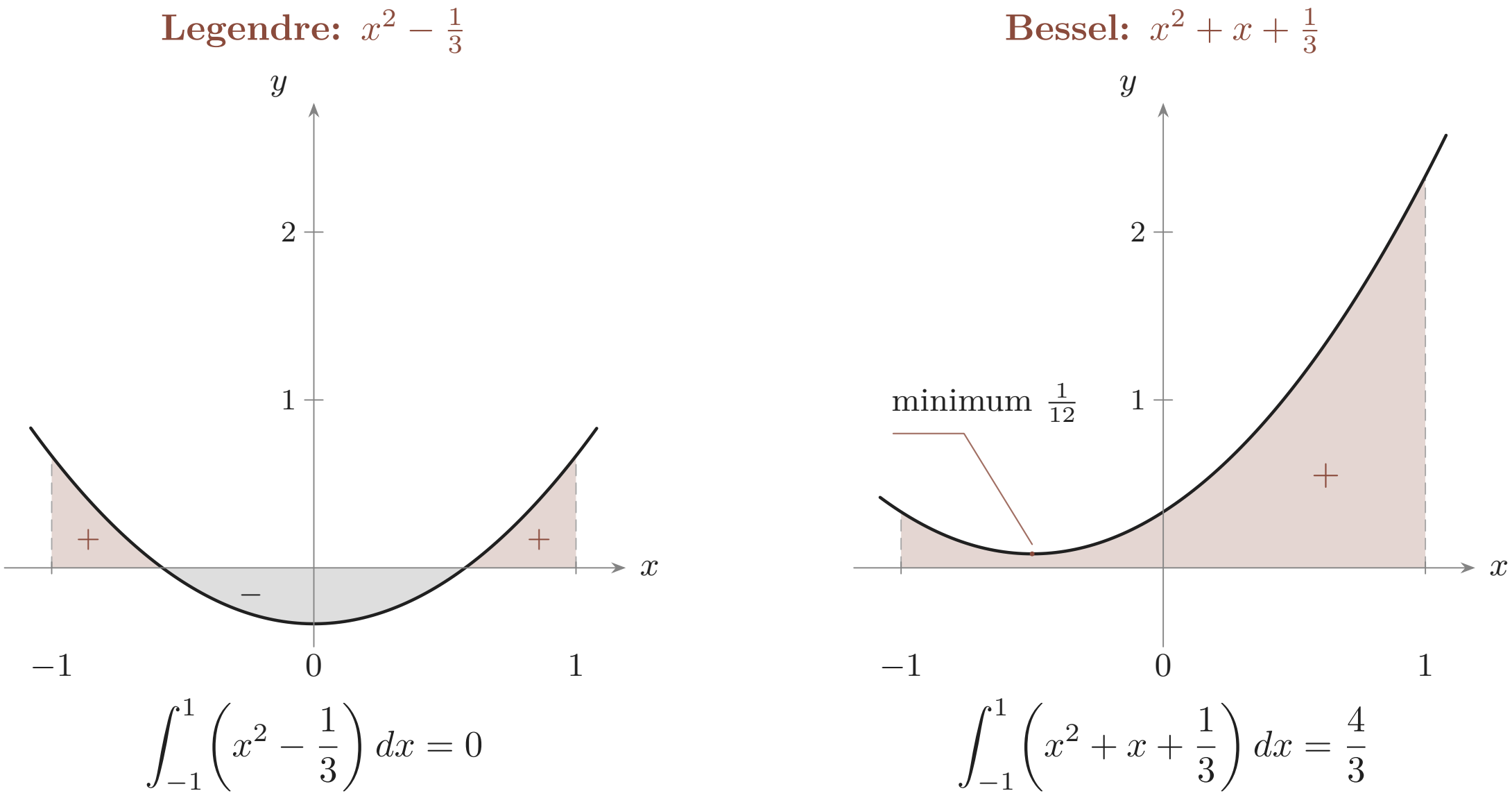

Take two Legendre polynomials, $1$ and $x^2-1/3$. To see what makes
them orthogonal, integrate their product from $-1$ to $1$. Over this
interval the area above the horizontal axis exactly balances the area
below it. The integral is therefore zero. Now try the same test with $1$ and the Bessel polynomial of degree two,
$x^2+x+1/3$. Write it as $(x+1/2)^2+1/12$. The square is never negative, so the
whole parabola lies above the axis. Wherever we put the ends of our
interval, there is no area below the axis to cancel the area above.
Giving different parts of the interval different positive weights
still leaves every contribution positive (Figure~\ref{fig:legendre-bessel}).

Routh singles out two features of the Legendre polynomials on his very
first page. The same two numbers, $-1$ and $1$, enclose all their zeros
and serve as the limits of integration \cite[pp.~245, 258]{routh}.
Where do those limits come from? They are the zeros of $1-x^2$, the
coefficient of $y''(x)$ in the Legendre equation. In the Bessel equation
that coefficient is $x^2$, so Routh's interval shrinks to the single
point $0$ \cite[pp.~256--258]{routh}. Sixty years before Routh,
Cauchy had shown how to integrate along a path in the complex plane
\cite[pp.~3--6]{cauchy1825}. Could integrating round the origin
recover the orthogonality of the Bessel polynomials?

In his 1929 paper, Salomon Chaim Bochner, then working in Munich,
asked what form the equation must have to admit a polynomial solution
of every degree \cite[pp.~730--731, (1)--(7)]{bochner}. In our notation his equation is
$$a_2(x)y''(x)+a_1(x)y'(x)+a_0(x)y(x)=\lambda_n y(x).$$
The coefficients can be arbitrary real- or complex-valued functions
on a common real interval. They stay fixed throughout the family.
When we put a polynomial solution of degree $n$ into the left-hand
side, we get the same polynomial multiplied by a number. That number,
$\lambda_n$, is called its \emph{eigenvalue}. It can vary with the degree.

Normalise the first three solutions to have leading coefficient one
and call them $1$, $P_1(x)$ and $P_2(x)$. The constant solution gives
$a_0(x)=\lambda_0$. Since $P_1'(x)=1$, the linear solution gives
$a_1(x)=(\lambda_1-\lambda_0)P_1(x)$. The quadratic has $P_2''(x)=2$,
so
$$2a_2(x)=(\lambda_2-\lambda_0)P_2(x)-a_1(x)P_2'(x).$$
Thus $a_1(x)$ has degree at most one and $a_2(x)$ at most two.
Subtracting $\lambda_0 y(x)$ from both sides gives precisely the form
Routh had chosen.

In Routh's equation~\eqref{eq:routh}, $a$ multiplies $x^2y''(x)$ and
$f$ multiplies $xy'(x)$. Comparing the terms of degree $n$ gives $\lambda_n-\lambda_0=an(n-1)+fn$. Routh obtained this relation
within his prescribed form, with $h(n)=\lambda_0-\lambda_n$
\cite[p.~249, (6)]{routh}.

Bochner reduced the equations to normal forms by changes of scale and
origin, allowing complex constants. He wrote the unknown function as a series in powers of $x$ and
substituted it into the equation. Comparing coefficients of like powers,
he could tell when the series would end and give a polynomial
\cite[pp.~731--732, (7)--(11)]{bochner}.
Routh too had compared coefficients when the multiplier was the same
for two different degrees \cite[pp.~255--256, note to Art.~18]{routh}. His neighbour rule links
polynomials of successive degrees.
Bochner asked only that the differential equation admit a
polynomial solution of every degree. He did not impose the
neighbour rule, let alone require its predecessor coefficient
$c_n$ to be nonzero. Alongside equations for the
four classical families, his list includes one for the powers
$P_n(x)=x^n$ \cite[p.~734, just before (12)]{bochner}. Here $xP_n(x)=P_{n+1}(x)$,
so $c_n=0$ for $n=1,2,\ldots$.

Bochner called this classification ``a very easy task'', while observing
that it did not seem to appear in the relevant literature
\cite[pp.~730--731]{bochner}.

As Bochner's doctoral student in the 1960s, Anthony William Knapp once remarked
dejectedly that his own work now seemed trivial. Bochner explained that
Knapp had finally understood it \cite[p.~56]{knapp}.

Knapp learnt from Bochner in conversation. The statistician Churchill
Eisenhart learnt from his book on Fourier integrals. In a 1984 interview
Eisenhart recalled that, despite his limited German, he found Bochner
easier to read in German than Wiener in English. Bochner wrote briefly, yet at each
step the reader knew which earlier result he was using. When Jerzy
Neyman was correcting Eisenhart's own writing, he told him,
``You've got to Bochnerize it'' \cite[p.~8]{eisenhart1984}.

In an interview with Lee Hochberg on \emph{To the Point},
broadcast on Rice University's KTRU radio on 7~March 1979,
Bochner discussed Albert Einstein and remarked:
``The greatest physicist of the 19th century, Clerk Maxwell,
was always in his lab, in his Cavendish lab.''\footnote{The recording
is preserved in Rice University's radio archive:
\url{https://archives.library.rice.edu/repositories/2/archival_objects/242173}.
Bochner returned to \emph{To the Point} on 27~March 1981 to discuss
the links between mathematics and the humanities:
\url{https://archives.library.rice.edu/repositories/2/archival_objects/244966}.}
Here is Maxwell again, whom we last encountered coming second to Routh
at Cambridge.

\begin{figure}[!ht]
\centering
\begin{minipage}[c]{49mm}
\centering
\includegraphics[viewport=633bp 300bp 1086.6bp 804bp,clip,
width=\portraitwidth,height=\portraitheight,keepaspectratio]{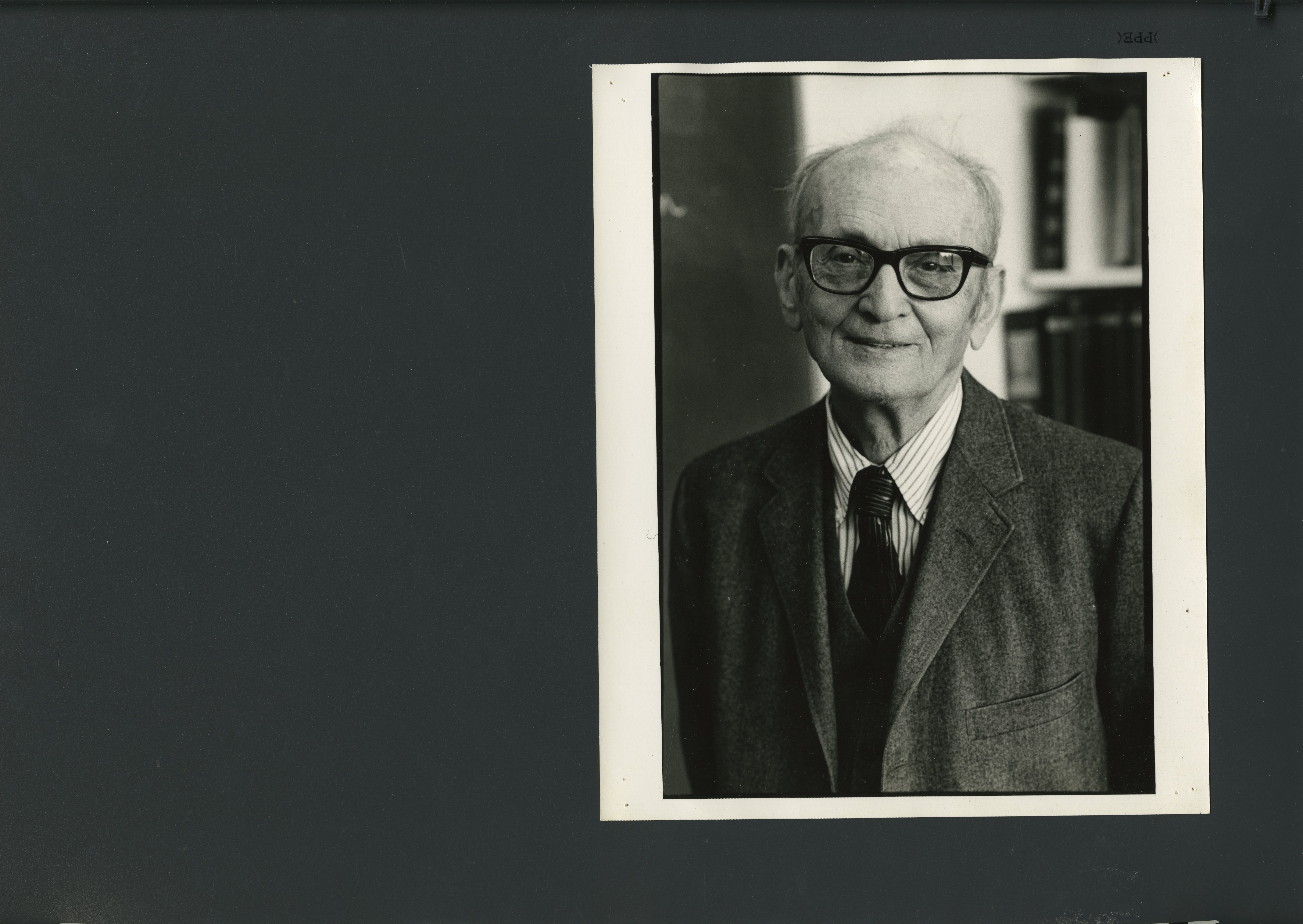}
\end{minipage}\hspace{10mm}%
\begin{minipage}[c]{80mm}
\raggedright
{\small\color{copper}Rice University Archives, undated portrait\par}
\vspace{7pt}
\noindent ``Now Bochner, he is really somebody.''\par
\smallskip
\noindent {\small Hermann Weyl, as recalled by Atle Selberg\par}
\end{minipage}
\caption{Salomon Bochner in later life.
By kind permission of the Woodson Research Center, Fondren Library, Rice University
(\href{https://archives.library.rice.edu/repositories/2/archival_objects/148803}{UA~0187, box~18, folder~19}).
At Bochner's seventieth-birthday banquet in
1969, Selberg recalled a conversation with Weyl. Knapp,
reporting William Veech's recollection, writes that Weyl said
``something close to'' the words quoted here \cite[p.~55]{knapp}.}
\label{fig:bochner}
\end{figure}

How does Bochner's equation give the neighbour rule~\eqref{eq:neighbour}?
The conclusion to retain is that, with distinct eigenvalues,
$xP_n(x)$ involves only $P_{n+1}(x)$, $P_n(x)$ and $P_{n-1}(x)$.
The calculation below may be left for a second reading.

Let $P_n(x)$
be a monic solution of degree $n$ for each $n=0,1,2,\ldots$.
Write $a_2(x)=ax^2+bx+c$ and $a_1(x)=fx+g$ as before, and expand
$xP_n(x)$ in these polynomials. For any polynomial $p(x)$, form
$a_2(x)p''(x)+a_1(x)p'(x)+(a_0(x)-\lambda_j)p(x)$.
On $P_k(x)$ this gives $(\lambda_k-\lambda_j)P_k(x)$.
A term disappears if its multiplier $\lambda_k-\lambda_j$ is zero.

For $n=1,2,\ldots$, apply this step to $xP_n(x)$ first
with $j=n-1$ and then with $j=n+1$. The product rule gives the first
result
$$(\lambda_n-\lambda_{n-1})xP_n(x)+2a_2(x)P_n'(x)+a_1(x)P_n(x).$$
In the second step, use the equation for $P_n(x)$, its derivative,
and the relation $\lambda_k-\lambda_0=ak(k-1)+fk$ obtained above.
The terms in $xP_n(x)$ and $P_n'(x)$ cancel, leaving
$\bigl(2b(\lambda_n-\lambda_0)+(f-2a)g\bigr)P_n(x)$.
In the original expansion, each coefficient of $P_k(x)$ has now been
multiplied by $(\lambda_k-\lambda_{n-1})(\lambda_k-\lambda_{n+1})$.
If the numbers $\lambda_k$ are all distinct, these steps erase only
the two neighbours. Any term of lower degree than $n-1$ would have
survived. Since only a multiple of $P_n(x)$ remains, no such term
was present in $xP_n(x)$. This gives the recurrence~\eqref{eq:neighbour}.
Even with distinct eigenvalues, the coefficient $c_n$ of the preceding
polynomial can be zero.

Two different degrees can give the same number. If $m<n$ and
$\lambda_m=\lambda_n$, both $P_m(x)$ and $P_n(x)$ satisfy the very
same differential equation. We can then add any multiple of $P_m(x)$
to $P_n(x)$ and still have a monic solution of degree $n$. Bochner
exhibited this freedom even for powers of $x$ \cite[pp.~733--734, (12)]{bochner}.
When two degrees have the same eigenvalue, the choice of polynomial matters.
In the final section we shall see how to choose the polynomials so that
the neighbour rule~\eqref{eq:neighbour} still holds.

\section*{Orthogonality: a guest under no obligation to be positive}
To explain \emph{orthogonal}, start with two real vectors. They are
perpendicular when the sum of their componentwise products is zero.
For polynomials $p(x)$ and $q(x)$, replace that sum by
$\mathbf l(p(x)q(x))$. Here $\mathbf l$ accepts a polynomial and
returns a number. It is a rule for comparing polynomials.

Specify its answers on powers:
$$\mathbf l(1)=2,\quad \mathbf l(x)=0,\quad
\mathbf l(x^2)=\frac23,\quad \mathbf l(x^3)=0,\quad
\mathbf l(x^4)=\frac25,\quad\ldots$$
Even powers receive two divided by one more than their exponent;
odd powers receive zero. For a sum, add the answers;
for a constant multiple, multiply the answer by that constant.
These instructions define a \emph{linear functional} on every polynomial.
The powers $1,x,x^2,\ldots$ form a basis because every polynomial is a
unique finite linear combination of them. Their assigned values therefore
determine $\mathbf l$ completely.
Its values on powers are called \emph{moments}. Integration from $-1$ to $1$
gives the same moments, so it agrees with $\mathbf l$ on every polynomial.

Two polynomials are orthogonal when the rule applied to their product
gives zero. Thus $1$ and $x^2-1/3$ are orthogonal with respect to $\mathbf l$:
$$\mathbf l(x^2-1/3)=\frac23-\frac13(2)=0.$$
The polynomial $x$ is orthogonal to both, since its product with either
contains only odd powers. At each later degree, subtract from $x^n$
suitable multiples of the preceding members to make it orthogonal to
each of them. For a preceding member $P_j(x)$, the multiple is
$\mathbf l(x^nP_j(x))/\mathbf l(P_j(x)^2)$. Its denominator is positive,
since it is the integral of a nonzero real square. Orthogonality of
the preceding members ensures that one subtraction does not undo
another. Thus $\mathbf l$ is the rule that makes the Legendre polynomials orthogonal to one another.

We use one fixed functional for the whole family and require a nonzero
answer on the square of each member. Otherwise the rule returning
zero for everything would pass every test. These square evaluations
may be negative or complex. For complex polynomials, the rule still
uses the ordinary product, without complex conjugation.

Here is why the neighbour rule follows. Take any orthogonal family
and denote its functional by $\mathbf u$. Write $P_n(x)$ for its monic member of degree $n$. Every polynomial of degree below $n$ is a sum of
constant multiples of the preceding members. For $0\le k\le n-2$, the polynomial
$xP_k(x)$ has degree below $n$, so
$$\mathbf u\bigl(xP_n(x)P_k(x)\bigr)
=\mathbf u\bigl(P_n(x)xP_k(x)\bigr)=0.$$
In the expansion of $xP_n(x)$, testing against $P_k(x)$ leaves
only its coefficient times the nonzero square evaluation of $P_k(x)$.
Only the terms in the neighbour rule~\eqref{eq:neighbour} remain.
To see why $c_n$ is nonzero for $n=1,2,\ldots$, group the same
product in two ways.
Expand $xP_n(x)$ in $(xP_n(x))P_{n-1}(x)$, and $xP_{n-1}(x)$ in
$P_n(x)(xP_{n-1}(x))$. Applying $\mathbf u$ gives
$$c_n=\frac{\mathbf u(P_n(x)^2)}{\mathbf u(P_{n-1}(x)^2)}\ne0.$$
Conversely, given such a recurrence with all $c_1,c_2,\ldots$ nonzero,
define $\mathbf u$ by giving $P_0(x)$ value one and every later
member value zero. Each multiplication by $x$ can lower the index by
at most one. Thus $\mathbf u(x^kP_n(x))=0$ for $k<n$, and
$\mathbf u(x^nP_n(x))=c_n\cdots c_1$ in each positive degree. Since
$P_n(x)-x^n$ has degree below $n$, this last value is also
$\mathbf u(P_n(x)^2)$. This gives
both orthogonality and nonzero square evaluations.

The powers in Bochner's list fail this test. Orthogonality of $1$ and
$x^2$ would require $\mathbf u(x^2)=0$, whereas the square of $x$ must
receive a nonzero answer. The powers are orthogonal if we take the dot product of their coefficient vectors. Requiring orthogonality with nonzero square
evaluations leaves just the four classical families at order two, up
to changes of scale and origin \cite[pp.~3--4]{castillogordillo}. Some of these
families contain adjustable constants, called parameters, which stay
fixed as the degree varies. For example, the Laguerre equation has one
parameter, $\alpha$, and reads
$$xy''(x)+(\alpha+1-x)y'(x)=-ny(x).$$
We call a choice of parameters \emph{regular} if one functional makes
the polynomials orthogonal in every degree and gives a nonzero value
on the square of each. For Laguerre this holds precisely when $\alpha$
is not a negative integer \cite[p.~3, Table~1]{castillogordillo}.

The Legendre, Chebyshev and Gegenbauer polynomials are special cases of
the Jacobi family, which has two parameters, $\alpha$ and $\beta$.
For each admissible fixed pair, its monic polynomial $y(x)$ of degree $n$ satisfies
$$\begin{aligned}
(1-x^2)y''(x)+\bigl(\beta-\alpha-(\alpha+\beta+2)x\bigr)y'(x)
=-n(n+\alpha+\beta+1)y(x).
\end{aligned}$$
Changing the pair changes the sequence. The choice $(\alpha,\beta)=(0,0)$ gives the
Legendre polynomials. A real or complex pair is regular precisely when
neither parameter is a negative integer and their sum is none of
$-2,-3,\ldots$ \cite[p.~3, Table~1]{castillogordillo}. In particular,
the pairs $(0,0)$, $(1,1)$ and $(2,2)$ used in our endpoint examples
all give orthogonal families in every degree.

In our earlier Bessel example, $2x+2$ multiplies the first derivative.
Replacing the first $2$ by a fixed parameter $\gamma$ gives the more
general Bessel equation \cite[p.~735, (13)]{bochner}
$$x^2y''(x)+(\gamma x+2)y'(x)=n(n+\gamma-1)y(x).$$
There is a polynomial of every degree precisely when $\gamma$ is neither
zero nor a negative integer \cite[p.~735]{bochner}. At $\gamma=0$, for
instance, a solution of degree one would have to satisfy $2y'(x)=0$.
For $\gamma=2$ we recover our example, and Routh's differentiation formula
\cite[p.~249, after (6), and p.~250, Art.~8]{routh} gives its monic solution in every degree,
$$B_n(x)=\frac{n!}{(2n)!}e^{2/x}\frac{d^n}{dx^n}\bigl(x^{2n}e^{-2/x}\bigr).$$
For $x\ne0$, differentiating $x^j e^{-2/x}$ gives
$(jx^{j-1}+2x^{j-2})e^{-2/x}$. After $n$ differentiations starting
from $x^{2n}e^{-2/x}$, the powers left when the exponential cancels
run from zero to $n$. The coefficient of $x^n$ before normalisation
is $(2n)!/n!$. The formula thus extends to a monic polynomial at $x=0$.

In Bochner's notation, $P_n^{(1)}(-x/2)$ is precisely $B_n(x)/B_n(0)$.
He used these polynomials in his expression for the Bessel function
$J_{n+1/2}$ \cite[p.~735, following (13)]{bochner}.
In 1949 Harry~LeVern~Krall and Orrin Frink credited Bochner with this
connection and called them the \emph{Bessel polynomials}. Their
differentiation formula sets the constant term to one
\cite[pp.~100, 104, (18)]{krallfrink}. In their formula for an
outward-travelling spherical wave, the argument of the polynomial is
purely imaginary and inversely proportional to the distance from the centre
\cite[pp.~102--103, (10)]{krallfrink}. This suggested the imaginary axis
to them as a path of integration. For their proof they chose a circle
round the very point where Routh's interval had shrunk to nothing.
One turn brings us back to our starting point, so the endpoint terms in
integration by parts cancel. Krall and Frink integrated the product of two
Bessel polynomials with the factor $e^{-2/z}$, where $z$ runs round the
unit circle. The result is zero whenever the degrees differ
\cite[p.~104, (15)--(17)]{krallfrink}.
The contributions need not be positive real numbers, so positivity
on the real axis no longer prevents cancellation.

The first three monic Bessel polynomials are $B_0(x)=1$, $B_1(x)=x+1$ and
$B_2(x)=x^2+x+1/3$. The circle integral, divided by its value on $1$,
defines a linear functional $\mathbf b$ with $\mathbf b(1)=1$.
Krall and Frink give its moments
\cite[p.~107, (30)]{krallfrink}, as
$$\mathbf b(x^k)=\frac{(-2)^k}{(k+1)!},\quad k=0,1,2,\ldots.$$
For example,
$$\mathbf b(B_2(x))=\frac23-1+\frac13=0,\quad
\mathbf b(B_1(x)^2)=-\frac13.$$
There is no contradiction: the square of a family member must receive
a nonzero answer, which may be negative.
Orthogonality of $1$ with $B_1(x)$ and $B_2(x)$ forces the first three
moments up to a common nonzero factor. No common rescaling makes
the square evaluations of both $1$ and $x+1$ positive.

The theory of orthogonal polynomials has too often mistaken its
favourite setting in a Hilbert space, where squared lengths cannot
be negative, for the limits of its subject. Insisting on
positivity in this algebraic question discards the Bessel family
before the classification begins.

Which orthogonal polynomials have orthogonal derivatives? On the
first page of a paper published in 1941, Harry Krall recalled that
the familiar answer, Jacobi, Laguerre and Hermite, depended on the
ordinary definition of orthogonality. That definition requires
positivity. On the last page he answered the same question for
what he called \emph{generalised orthogonal polynomials}. These
are the polynomials we have been calling simply \emph{orthogonal}.
Fourth on his list came ``the polynomial solutions of (5)''
\cite[pp.~261--264, (5) and (iv)]{krall1941}. Eight years later
Krall and Frink printed the same equation as~(2) on their first
page. By then its solutions had acquired a name, the
generalised Bessel polynomials \cite[p.~100, (2)]{krallfrink}.

Pascal Maroni developed his theory of orthogonal polynomials
in terms of linear functionals, drawing on the theory of
topological vector spaces. In one of his many papers on the
subject, published in 1985, he began by naming the classical
families, in this order: Jacobi, Bessel, Laguerre and Hermite.
He went on to recall the property Krall had studied. The derivatives
of the polynomials of positive degree form another orthogonal
sequence, for a functional that may differ from the original one
\cite[p.~269]{maroni1985}. Further down the same page Maroni tells
us that his results answer two questions posed by Richard Askey.

Askey himself opened his review of the note for \emph{Zentralblatt
MATH} with the words ``The only orthogonal
polynomials whose derivatives are also orthogonal are the classical
polynomials of Jacobi, Laguerre and Hermite'' \cite{askeyreview}.
Strike out \emph{classical}. Under Maroni's definition of orthogonality
the assertion is still false. The word that does the damage is
\emph{only}. Positivity would save the assertion. Krall had taken
care to say so in 1941. Askey nowhere mentions it. The counterexample
to the first sentence of Askey's review is the second name in the
first sentence of Maroni's introduction.%
\footnote{Maroni requires $\mathcal L(P_n^2)\ne0$ \cite[p.~270]{maroni1985}.
We can check the counterexample with the moments above. Taking
$f(x)=x^k$ gives $\mathbf b(x^2 f')=-\mathbf b((2x+2)f)$, hence
the identity holds for every polynomial $f$. Put $f=B_n'B_m$ and
use the Bessel equation. For $m,n\ge1$ we get
$\mathbf b(x^2B_n'B_m')=-n(n+1)\mathbf b(B_nB_m)$.
The right-hand side vanishes precisely when $m\ne n$, so the
derivatives are orthogonal for $f\mapsto\mathbf b(x^2f)$.}
The Bessel polynomials had survived differentiation but not the review.

In the proceedings of the 1984 Bar-le-Duc meeting, published in 1985,
Andrews and Askey themselves called the three-family definition
``too narrow a definition'' \cite[p.~36]{andrewsaskey1985}.
Their wider definition included families such as the
Wilson and $q$-Racah polynomials \cite[pp.~52, 55--57]{andrewsaskey1985},
extending the scope to difference and $q$-difference equations while
retaining positive measures \cite[p.~37]{andrewsaskey1985}.
The label could evidently be enlarged; Bessel's algebraic credentials
should hardly have required a special dispensation.
Any extension that treats this exclusion as an algebraic necessity
merely passes the original restriction on to the definitions that follow.

The same three-family convention is used today in the
\emph{Digital Library of Mathematical Functions} (DLMF), the online
reference maintained by the US National Institute of Standards and
Technology.\footnote{The DLMF was developed to revise and expand
Abramowitz and Stegun's 1964 \emph{Handbook of Mathematical
Functions}; project history:
\url{https://dlmf.nist.gov/about/}.
Askey's role in the project is described at
\url{https://dlmf.nist.gov/about/bio/RAAskey}.
The main references for Chapter~18 are listed at
\url{https://dlmf.nist.gov/18}.
The classical list is at
\url{https://dlmf.nist.gov/18.3\#I1.ix2}.
These pages and \S18.34 consulted in November 2026.}
In \S18.2 the DLMF explicitly adopts nonnegative weights and positive
measures. That restriction defines its setting; it does not settle
the algebraic classification discussed here.
The opening classical list in \S18.3 contains the Jacobi,
Laguerre and Hermite families. Among their characterising
properties we find, once again, the orthogonality of their
derivatives.
The closing paragraph of that same section acknowledges that
Bessel polynomials are often included among the classics, then
adds: ``However, in general they are not orthogonal with respect
to a positive measure, but a finite system has such an
orthogonality.'' Its full treatment of the Bessel polynomials,
\S18.34, nevertheless appears under ``Other Orthogonal
Polynomials'' \cite{dlmf}.

For Routh, orthogonality was something to be established under
suitable conditions, rather than something to be assumed.
Bochner assumed no orthogonality at all. Krall's question, to which
we now turn, likewise makes no demand for positivity.
We still cherish the hope that the guardians of orthodoxy will one day
admit the Bessel polynomials to the classical common room and retire
positive measures from the admissions committee.

There is an elementary clue to the number four. Over the complex
numbers, the nonzero coefficient $a_2(x)$ of $y''(x)$ can be constant,
linear, quadratic with distinct zeros, or quadratic with a repeated
zero. Routh distinguished two real roots from a conjugate pair. A complex
change of variable takes either pair to $-1$ and $1$, so both have
the same Jacobi pattern \cite[pp.~247, 250]{routh}, \cite[pp.~78--79]{natanson}.
The four patterns describe the possibilities for the highest coefficient.
The equation must still serve a whole orthogonal family.

\section{Krall removes the ceiling}
A 1957 report of the US National Security Agency lists Harry L. Krall of
Pennsylvania State University as a former employee \cite[pp.~55, 57]{nsamath1957}.
He appears to be the ``Dr. H. L. Krall'' whom a declassified history names
among the authors of the US Navy's wartime papers on ENIGMA \cite[p.~58]{stahly}.

Before the war, in 1938, Krall had asked which orthogonal families could satisfy,
in every degree, one fixed differential equation of any finite
positive order $r$ \cite[pp.~705--706]{krall1938}. Here $y^{(r)}(x)$ denotes
the $r$th derivative:
\refstepcounter{equation}\label{eq:krall}
$$a_r(x)y^{(r)}(x)+\cdots+a_2(x)y''(x)+a_1(x)y'(x)+a_0(x)y(x)=\lambda_n y(x).\eqno(\theequation)$$
The highest coefficient $a_r(x)$ is not identically zero.
Krall called his families \emph{Tchebycheff sets}. He specified real
or complex moments for which the orthogonal construction works in every
degree \cite[pp.~705--706, (2)--(3)]{krall1938}. The neighbour rule
therefore follows. Routh had already brought the two rules together at
order two.

The name \emph{Bochner--Krall problem} joins Bochner's classification
at order two to Krall's question for orthogonal families at any finite
order \cite[p.~2]{hst}. The earliest use we have traced of the two names together
is in a 1988 report by Harry Krall's son Allan Morton Krall and Lance
Littlejohn, entitled \emph{Differential equations and Bochner--Krall
orthogonal polynomials}
\cite[ref.~14]{ekklo1992}. Luc Haine used ``the Bochner--Krall problem''
in the title of his 2001 survey \cite[pp.~141--142]{haine2001}. In our view, it was the
oldest open classification problem in the theory of orthogonal polynomials.

\begin{figure}[!ht]
\centering
\begin{minipage}[c]{49mm}
\centering
\includegraphics[width=\portraitwidth,height=\portraitheight,keepaspectratio]
  {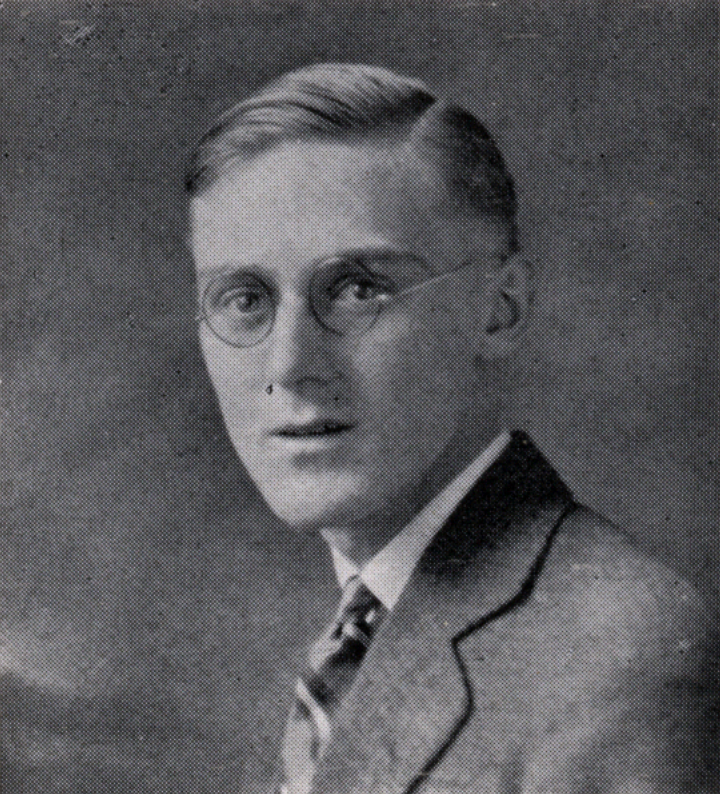}
\end{minipage}\hspace{10mm}%
\begin{minipage}[c]{80mm}
{\small\color{copper}Gettysburg College, 1927\par}
\vspace{7pt}
``Here is the \emph{real} student! LeVern isn't satisfied at all
if he gets anything below the grade of `A.' Without doubt he
will some day win great renown in the realms of mathematics
and physics, for here lie his especial interests.''
\end{minipage}
\caption{Harry LeVern Krall, \emph{Spectrum} (1927) \cite{spectrum1927}. By kind permission of the College
Archives, Musselman Library, Gettysburg College, Gettysburg, Pennsylvania.}
\label{fig:krall}
\end{figure}

When Littlejohn was Allan Krall's doctoral student, Harry Krall
suggested a problem to his son for Littlejohn to tackle. What happens if
we add different positive multiples of $f(-1)$ and $f(1)$ to the Legendre
functional $\mathbf l(f(x))$? Harry Krall thought the minimum
differential order---the lowest order of a fixed equation serving
the whole resulting family---would be six \cite[pp.~vii--viii]{gesztesy}.

Allan Krall's 2002 monograph takes this mathematical inheritance
into Hilbert spaces and boundary-value problems. Separate chapters
treat equations of order two, four, six and higher
\cite[pp.~237--300, Chapters~XIV--XVII]{amkrall2002}.
Questions can make remarkably durable family heirlooms.

The word \emph{fixed} matters. One polynomial alone can be annihilated
by differentiating it more times than its degree. That instruction
changes with the polynomial. Krall asks for the same differential expression, coefficients and all,
to work in every degree.

The argument with Bochner's first three degrees works at any order.
The constant solution fixes $a_0(x)$. For $j=1,2,\ldots,r$, a monic
solution of degree $j$ has a nonzero constant $j$th derivative, and
all higher derivatives vanish. Once the lower coefficients are known,
the equation forces $a_j(x)$ to be a polynomial of degree at most $j$.
Allan Krall gives the same deduction in his account of the
problem \cite[p.~226]{amkrall2002}.

The degree bound on $a_r(x)$ now allows up to $r$ zeros. Counting
possible root patterns no longer gives a list of four. Yet raising
the order need not change the polynomial family. Harry Krall opened his paper
by iterating the Legendre equation \cite[p.~705]{krall1938}. We can
do the same with our first example. Take the Hermite polynomial $H_n(x)$.
First form $g(x)=-H_n''(x)+2xH_n'(x)$, then apply the same instruction
to $g(x)$, forming $-g''(x)+2xg'(x)$. The first result is $2nH_n(x)$
and the second is $4n^2H_n(x)$. Expanding gives
$$H_n^{(4)}(x)-4xH_n'''(x)+(4x^2-4)H_n''(x)+4xH_n'(x)=4n^2H_n(x).$$
Every Hermite polynomial still satisfies the equation. Applying the
instruction ten times gives an equation of order twenty for the same
family. The same construction raises the order of an equation for any
of the four classical families.

One of the four makes a curious appearance in Krall's 1940
classification of equations of order four
\cite{krall1940}, \cite[p.~98]{jackson1941}. On page~4 Krall names
Jacobi, Laguerre and Hermite as classical and tells us that he will
discard the iterates of their equations. On page~17 he recognises
another iterate and adds, ``Its solutions are non-classical''
\cite[p.~17, Case~7.11]{krall1940}. This one he keeps. What was he
iterating? A change of scale takes us straight back to the Bessel
equation we met in Bochner \cite[p.~735, (13)]{bochner}.%
\footnote{In Krall's notation \cite[pp.~16--17, Case~7.11]{krall1940}
take $r=4$ and $a=14$, so that $a-r^2+2=0$. Put $x=2z$. What
remains is $L(L(y))$, where $L(y)=z^2y''(z)+(2z+2)y'(z)$ is
the Bessel instruction \cite[p.~100, (1)]{krallfrink}.}

In the abstract of the talk that led to his 1941 paper, Krall
had singled out one of his four nonclassical families. Its
derivatives were themselves orthogonal
\cite[p.~422, no.~289]{krall1940abstract}, \cite[p.~261, footnote~1]{krall1941}.
Bessel, fourth on the list of 1941, comes second on the list of
1940 \cite[p.~24]{krall1940}. The last case on that earlier list
includes the genuinely new family Krall had found in 1938,
orthogonal for a positive measure
\cite[pp.~717--718, (18) and footnote~5]{krall1938}.
Could this last family be obtained from a classical one? Could every
orthogonal family satisfying an equation of higher order be obtained in that way?

Even a long classical beginning can deceive us. Replace $x$ by
$x/\sqrt{2}$ in $H_n(x)$ and make the result monic again.
The rescaled Hermite polynomial $\widetilde H_n(x)=2^{n/2}H_n(x/\sqrt{2})$
satisfies $\widetilde H_n''(x)-x\widetilde H_n'(x)=-n\widetilde H_n(x)$.
Now add a fourth derivative and call the monic solutions of the new
equation $P_n(x)$:
$$P_n^{(4)}(x)+P_n''(x)-xP_n'(x)=-nP_n(x).$$
Through degree three, $P_n(x)=\widetilde H_n(x)$. They are $1,x,x^2-1,x^3-3x$.
The added derivative vanishes on all four. The next solution is
$P_4(x)=\widetilde H_4(x)-6=x^4-6x^2-3$, and
$$xP_3(x)=P_4(x)+3P_2(x)+6P_0(x).$$
The term $6P_0(x)$ violates the neighbour rule, which allows only
degrees four, three and two. The differential equation still holds,
but the sequence is not orthogonal.

An added derivative of order $r\ge4$ leaves the lower degrees
unchanged. In degree $r$ it contributes the constant $r!$, so the
monic solution differs from the rescaled Hermite polynomial by
$-(r-1)!$. The recurrence therefore fails at degree $r-1$.
Since $r$ can be arbitrarily large, any fixed number of initial
checks can miss the failure.

\section{Reading the family in two directions}
Fix the degree $n$: the differential rule returns $\lambda_n$ times
$P_n(x)$. Fix the variable $x$: the recurrence combines neighbouring
entries of $P_0(x),P_1(x),\ldots$ and returns $x$ times that sequence.
Each is an \emph{eigenvalue} relation: an operation reproduces its
input multiplied by a number. The numbers here are $\lambda_n$ and $x$.

One variable is continuous; the other counts the degree. The same
family has two spectral descriptions, a phenomenon called
\emph{bispectrality}. Neither description guarantees the other.
Krall's question requires both, throughout the whole family. The
search gave a new use to a much older way of turning known equations
into new ones.

\section{Darboux: reverse two actions}
Gaston Darboux's 1882 note occupies four printed pages
\cite{darboux1882}. At Darboux's jubilee in 1912, Henri Poincar\'e
could not promise a short speech. He blamed Darboux for making too many
discoveries to pass over in silence \cite[p.~450]{poincare1912}.

The question in that brief note is how knowing one solvable equation
can supply others. Two weeks earlier, Darboux had pointed out that his
theorem could be deduced from Moutard's result on functions of two
variables \cite[p.~1345]{darboux1882sphere}. Moutard himself had used that
result in 1875 to address a different question about equations in one
variable \cite[pp.~729--730]{moutard1875}. We can see a simple modern form of the idea
using only differentiation.

Take the monic Legendre polynomial of degree three and its derivative:
$$p(x)=x^3-\frac35x,\quad q(x)=p'(x)=3x^2-\frac35.$$
The first action differentiates. The second replaces a polynomial
$f(x)$ by
$$2xf(x)-(1-x^2)f'(x).$$
Starting with $p(x)$, differentiation gives $q(x)$; the second action
then gives $12p(x)$. Starting with $q(x)$ and reversing the actions
gives the same factor twelve:
$$\begin{aligned}
2xp'(x)-(1-x^2)p''(x)&=12p(x),\\[7pt]
\bigl(2xq(x)-(1-x^2)q'(x)\bigr)'&=12q(x).
\end{aligned}$$
Differentiating the first identity changes its right side to
$12q(x)$ and its left side to the reversed pair acting on $q(x)$.
The first action has produced a solution of another equation. On
expanding, the derivative of $2xq(x)$ contributes $2q(x)$. Moving
this term to the right and changing signs gives
$$(1-x^2)q''(x)-4xq'(x)=-10q(x).$$
The cubic has become a quadratic, and its equation has changed with it.

The exchange works for every Legendre polynomial of degree $n=1,2,\ldots$,
with $n(n+1)$ replacing twelve. Its derivative has degree $n-1$;
letting $n$ run from one upwards gives another whole sequence.

The derivatives of the Legendre polynomials are orthogonal for
a new functional $\mathbf j$. We obtain it from the Legendre
functional $\mathbf l$ by setting
$$\mathbf j(f(x))=\mathbf l\bigl((1-x^2)f(x)\bigr).$$
To apply the new rule, first multiply the test polynomial by $1-x^2$,
then apply the old rule $\mathbf l$. The resulting orthogonal
polynomials, after monic normalisation, are the Jacobi polynomials
with parameters $(1,1)$ \cite[Eq.~18.9.15]{dlmf}.
For the cubic above, dividing $q(x)$ by three gives $x^2-1/5$,
rather than the Legendre quadratic $x^2-1/3$. Both the polynomial
and its equation have changed, but the new equation is still the
Jacobi equation, now with its parameters changed from $(0,0)$ to $(1,1)$.

The same idea works for the neighbour rule. Begin with the Legendre
polynomials $x$ and $x^2-1/3$. What multiple of $x$ should we add
to the quadratic to make it divisible by $x+1$? At $-1$ the quadratic
takes the value $2/3$, so adding $2x/3$ does the job.
$$x^2-\frac13+\frac23x=(x+1)\left(x-\frac13\right).$$
The quotient $x-1/3$ is the polynomial of degree one in a new family.

The construction works in every degree. Start with a monic orthogonal
family $P_n(x)$ and its functional $\mathbf u$. Choose a point $a$
at which none of the polynomials vanishes. To make $P_{n+1}(x)$
divisible by $x-a$, subtract just enough of $P_n(x)$ to give zero
at $a$. This determines the multiple $r_n$ and the quotient $Q_n(x)$.
$$r_n=\frac{P_{n+1}(a)}{P_n(a)},\quad
  (x-a)Q_n(x)=P_{n+1}(x)-r_nP_n(x).$$
The quotient again has leading coefficient one.

For the new functional, first multiply by $x-a$, then apply $\mathbf u$.
Why are the quotients orthogonal for this rule? Multiply the last
identity by any polynomial of degree below $n$ and apply $\mathbf u$.
Both terms on the right give zero by the old orthogonality. If we
multiply by $Q_n(x)$ itself instead, the $P_{n+1}(x)$ term still gives
zero. In the other term we may replace $Q_n(x)$ by $P_n(x)$, since
their leading terms agree and their difference is orthogonal to $P_n(x)$.
The new functional therefore gives $-r_n\mathbf u(P_n(x)^2)\ne0$ on
$Q_n(x)^2$.

Conversely, how do we write an old polynomial in the new family? At $x=a$
the old neighbour rule~\eqref{eq:neighbour} gives
$a-b_n-r_n=c_n/r_{n-1}$. Using this in the same rule at $x$ and
cancelling $x-a$ gives a second identity,
$$P_n(x)=Q_n(x)-\frac{c_n}{r_{n-1}}Q_{n-1}(x),\quad n=1,2,\ldots,$$
with $P_0(x)=Q_0(x)=1$. In our example this simply reads
$x=(x-1/3)+1/3$.

Now start with $(x-a)Q_n(x)$ for $n=1,2,\ldots$. The first identity
gives two $P$'s. By the second, each is a sum of at most two $Q$'s.
Only degrees $n+1$, $n$ and $n-1$ can appear. This is the new neighbour rule
once we add $aQ_n(x)$ to both sides. Start instead with $(x-a)P_n(x)$
and use the identities in the opposite order. We recover the old
neighbour rule in precisely the same way. Exchanging the order of
these two steps is the Darboux transformation of the recurrence.
These steps preserve the neighbour rule and orthogonality. Preserving
a fixed differential equation with polynomial coefficients requires
additional conditions; only steps that also meet them are relevant
to Krall's question.

For Legendre, repeat the construction at $a=1$ after the step at
$a=-1$. Taking the second factor as $1-x$ gives
$(x+1)(1-x)=1-x^2$, the multiplier in
$\mathbf j$. Changing the sign of a functional leaves its orthogonal
polynomials unchanged. How much of the original functional can we recover if we know its
values only on multiples of $x-a$?

\section{Where new families enter}
Suppose two functionals agree on every multiple of $x-a$. Their
difference $\mathbf d$ vanishes on all those multiples. Every
polynomial has the form $f(x)=f(a)+(x-a)g(x)$, with $g(x)$ again a
polynomial. Applying $\mathbf d$ gives
$\mathbf d(f(x))=f(a)\mathbf d(1)$.
The two functionals therefore differ only by a multiple of evaluation
at $a$. Multiplying the input by $x-a$ erases the coefficient of that
evaluation. In reversing the multiplication, we are free to choose
the coefficient.

For Krall's question, the recovered functional must give orthogonal
polynomials in every degree and a nonzero value on the square of each.
They must all satisfy the same differential equation~\eqref{eq:krall},
with only the number $\lambda_n$ allowed to vary with the degree.

The factor $1-x^2$ has two zeros, $-1$ and $1$, so we can choose
two coefficients. Start with the Legendre functional $\mathbf l$
and give both endpoints the same fixed real coefficient $M\ge0$:
$$\mathbf v_{M,M}(f(x))=\mathbf l(f(x))+M\bigl(f(-1)+f(1)\bigr).$$
For every polynomial $f(x)$,
$$\mathbf v_{M,M}\bigl((1-x^2)f(x)\bigr)
=\mathbf l\bigl((1-x^2)f(x)\bigr)=\mathbf j(f(x)).$$
The factor $1-x^2$ vanishes at both endpoints, so both additions
disappear and every $M$ gives the same $\mathbf j$.

At $M=0$ we recover the Legendre polynomials. At $M=1$, the new rule gives
$\mathbf v_{1,1}(1)=4$ and $\mathbf v_{1,1}(x^2)=8/3$. The odd moments still vanish, so the monic quadratic is even.
Orthogonality to $1$ gives $x^2-(8/3)/4=x^2-2/3$
in place of the Legendre polynomial $x^2-1/3$. This is Harry Krall's
own example: on the last page of his 1938 paper he adds one unit at each
endpoint and gives the fourth-order equation, with $(x^2-1)^2$ multiplying
$y^{(4)}(x)$ \cite[p.~718, (18) and footnote~5]{krall1938}. Repeating the Hermite instruction
left the polynomials unchanged; these endpoint evaluations have
changed them.

The factors $1+x$ and $1-x$ give the two Darboux steps. Reversing
them takes us from the common Jacobi functional $\mathbf j$ back to
$\mathbf v_{M,M}$ once we choose the endpoint coefficients.

\section{The difficult word is every}
Starting with a classical family, suitable Darboux steps give new
examples. Krall's question runs in the opposite direction. We are
handed an unknown family obeying both rules, at a differential order
with no prescribed upper bound. Neither its source nor a route from
that source is supplied. Proving that a finite route from the
classical list must exist is the classification bottleneck.

For a full orthogonal family, it is enough to identify the members
in all sufficiently large degrees. To recover the earlier ones, work
backwards through the neighbour rule~\eqref{eq:neighbour}. The
coefficient of $x^n$ in $xP_n(x)-P_{n+1}(x)$ gives $b_n$.
Subtract $b_nP_n(x)$ and the result is $c_nP_{n-1}(x)$. Its leading
coefficient is $c_n$, which is nonzero. Division gives $P_{n-1}(x)$
and the same step works back to degree zero.

Gr\"unbaum and Haine recovered Krall's examples through
recurrence Darboux transformations and conjectured in 1996 that
repeated Darboux transformations give every solution of the
classification problem. They also pointed to the absence of Hermite and
Bessel polynomials among the sources of the new examples
\cite[pp.~150, 153, \S4(a), (e)]{grunbaumhaine}. Researchers
also studied differential instructions that give the same answer in
either order \cite[p.~331]{bhy} and extended constructions from the
Laguerre polynomials \cite[p.~271]{ghh}.

Emil Horozov and Boris Shapiro were both students of Vladimir Igorevich
Arnold, one of the great mathematicians of the 20th century.
Together with Milo\v{s} Tater, they stated a precise
conjectural classification \cite[p.~5, Conjecture~1.7 and footnote~3]{hst}.
For families obeying our two rules, it specifies which sources can give
new examples: Laguerre with a positive integer parameter, or Jacobi
with at least one positive integer parameter, followed by finitely many
Darboux steps in the recurrence. The Hermite and Bessel families
should remain classical.
Formulating a conjecture of this precision calls for living and
breathing the problem almost as much as solving it does.

In our view, Horozov's work contains the deepest insights into this
problem. The strength of his mathematics was matched by his resolve
in confronting wrongdoing within the scientific community. In 2011,
\emph{Nature} reported his efforts to expose irregularities in
Bulgarian research funding \cite{abbott2011}. Colleagues later
denounced his forced early retirement from Sofia University as
retaliation; a court ordered his reinstatement \cite{horozov2015}.

\section{Recognising the architecture}
In \emph{Alegato por el \'arbol} (\emph{In Defence of the Tree}),
Francis Hall\'e records twenty-four architectural models
\cite[p.~43, Fig.~9]{halle2019}.
Figure~\ref{fig:architecture} shows contrasting forms in
\emph{Chenopodium}, \emph{Eryngium} and \emph{Ochagavia}.
Hall\'e, Danton and Perrier assign all three to Leeuwenberg's model
\cite[p.~340, Fig.~9A--C]{halle2007}. Each upward-growing shoot ends in a flowering
structure; new shoots below its tip take over growth.
Their different outlines share this repeated rule.

The whole sequence is our plant, and its recurrence describes
growth from one degree to the next. Different recurrences can share
a classical origin, just as different plants can share a rule of growth.

Now choose the two endpoint additions to the Legendre functional independently:
\refstepcounter{equation}\label{eq:endpoint}
$$\mathbf v_{M,N}(f(x))=\mathbf l(f(x))+Mf(-1)+Nf(1),\quad M,N\ge0.\eqno(\theequation)$$
The Legendre functional is positive on the square of every nonzero real
polynomial $p(x)$. Adding $Mp(-1)^2+Np(1)^2$ preserves this positivity, so every pair
gives a full orthogonal family. For Legendre the minimum order is two without
additions. Order four occurs whenever exactly
one endpoint coefficient is positive or both are positive and equal.
Unequal positive coefficients give order six
\cite[p.~30]{koekoek2000}, \cite[pp.~411--412, (2.1)--(2.2)]{littlejohn1983}.
For $(M,N)=(0,0),(1,1),(1,4)$ this gives minimum orders $2,4,6$.

Multiplying $f(x)$ by $1-x^2$ makes its values at $-1$ and $1$ zero,
whatever $M$ and $N$ are:
$$\mathbf v_{M,N}\bigl((1-x^2)f(x)\bigr)
=\mathbf j(f(x))=\mathbf l\bigl((1-x^2)f(x)\bigr).$$
Here $\mathbf j$ is the Jacobi $(1,1)$ functional from the derivative example.

For $f(x)=1$, the left side is
$\mathbf v_{M,N}(1)-\mathbf v_{M,N}(x^2)$. The functionals $\mathbf v_{0,0}$,
$\mathbf v_{1,1}$ and $\mathbf v_{1,4}$ give $2$, $4$ and $7$ on $1$,
and $2/3$, $8/3$ and $17/3$ on $x^2$, in the same order:
$$2-\frac23=4-\frac83=7-\frac{17}3=\frac43.$$
For $k=0,1,2,\ldots$, let $\mu_k=\mathbf v_{M,N}(x^k)$. The same
subtraction takes the value on $x^{k+2}$ from the value on $x^k$:
$$\begin{aligned}
\mu_k&=\frac{1+(-1)^k}{k+1}+M(-1)^k+N,\\[7pt]
\mu_k-\mu_{k+2}&=\frac{2(1+(-1)^k)}{(k+1)(k+3)}
=\mathbf j(x^k).
\end{aligned}$$
The contribution $M(-1)^k+N$ is the same at $k$ and $k+2$, so it
cancels. Agreement on every power gives agreement on every polynomial.

We can recover the same Jacobi $(1,1)$ polynomials directly from each
of these families. For a fixed
pair $(M,N)$, let $F_n(x)$ be the monic polynomial of degree $n$
orthogonal for $\mathbf v_{M,N}$. Start with $F_{n+2}(x)$ and add
$A_n$ times its immediate predecessor and $B_n$ times the one before that to make the sum vanish
at $-1$ and $1$. Dividing by $(x-1)(x+1)$ gives the same quotient for
every pair, the monic Jacobi polynomial $J_n(x)$ with parameters
$(1,1)$ and functional $\mathbf j$:
$$\begin{aligned}
F_{n+2}(x)+A_nF_{n+1}(x)+B_nF_n(x)
=(x^2-1)J_n(x),\quad n=0,1,2,\ldots.
\end{aligned}$$
To see why the two endpoint conditions suffice, take any polynomial
$q(x)$ of degree below $n$. Then
$$\mathbf v_{M,N}\bigl((x^2-1)J_n(x)q(x)\bigr)
=-\mathbf j\bigl(J_n(x)q(x)\bigr)=0.$$
Thus the expansion of $(x^2-1)J_n(x)$ in the $F_k(x)$ has no terms
below degree $n$. Its leading coefficient is one, so it has
the required form and vanishes at both endpoints. Conversely, if any
such sum vanishes there, its monic quotient is orthogonal to all
lower degrees for $\mathbf j$, by the same identity. It must be $J_n(x)$.
This also determines $A_n$ and $B_n$ uniquely.

\enlargethispage{\baselineskip}
For $n=4$, combine $F_6(x)$, $F_5(x)$ and $F_4(x)$ in this way.
The result is the same for every pair $(M,N)$:
$$x^6-\frac53x^4+\frac57x^2-\frac1{21}
=(x^2-1)\left(x^4-\frac23x^2+\frac1{21}\right).$$
The same $J_4(x)$ appears for $M=1/100$ and $N=1$, another family of minimum order six.

Three consecutive members thus recover a polynomial of the source family
in every degree. The same argument
works with $d+1$ members if multiplication by a fixed polynomial of
degree $d$ connects two functionals with full orthogonal families
and nonzero square evaluations. Use $d$ coefficients to cancel the
remainder on division. Orthogonality identifies the quotient once it
is made monic. Here we knew the factor $1-x^2$ in advance. Krall's
question asks us to find the source and the finite connection from
the two rules alone.

\begingroup
\setlength{\abovedisplayskip}{4pt plus 2pt minus 1pt}
\setlength{\belowdisplayskip}{4pt plus 2pt minus 1pt}
\setlength{\abovedisplayshortskip}{0pt plus 1pt}
\setlength{\belowdisplayshortskip}{3pt plus 1pt minus 1pt}
\interfootnotelinepenalty=10000\relax

Add endpoint values to Jacobi $(1,1)$; Figure~\ref{fig:architecture}
uses Jacobi $(2,2)$ as the common source:
\begin{figure}[p]
\centering
\begingroup
\setlength{\jot}{0pt}
\begin{tikzpicture}[x=1mm,y=1mm,line cap=round,line join=round,
 font=\fontsize{10.5}{12.3}\selectfont]
\path (-1,0)--(153,0);
\node[anchor=north,font=\normalsize\bfseries,text=ink,inner sep=0pt]
 (heading) at (77,0) {One architecture, three forms};
\node[anchor=north,inner sep=0pt,below=2mm of heading.south]
 (plants) {\includegraphics[height=65mm]{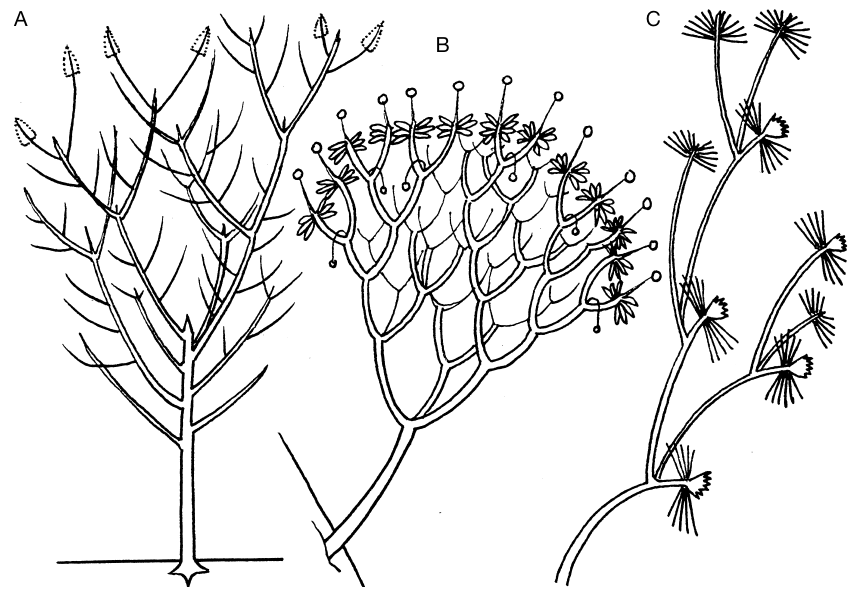}};
\node[anchor=north,font=\small\itshape,inner sep=0pt]
 at (50.4,0 |- plants.south) [yshift=-2mm] {Chenopodium};
\node[anchor=north,font=\small\itshape,inner sep=0pt]
 at (81.3,0 |- plants.south) [yshift=-2mm] {Eryngium};
\node[anchor=north,font=\small\itshape,inner sep=0pt]
 at (111.1,0 |- plants.south) [yshift=-2mm] {Ochagavia};
\node[anchor=north,font=\scriptsize,text=ink!75,inner sep=0pt]
 at (50.4,0 |- plants.south) [yshift=-6mm] {3 m};
\node[anchor=north,font=\scriptsize,text=ink!75,inner sep=0pt]
 at (81.3,0 |- plants.south) [yshift=-6mm] {1.5 m};
\node[anchor=north,font=\scriptsize,text=ink!75,inner sep=0pt]
 at (111.1,0 |- plants.south) [yshift=-6mm] {shoot shown};
\coordinate (labels) at ($(plants.south)-(0,10mm)$);
\draw[ink!25,line width=.35pt] (2,0 |- labels)--(152,0 |- labels);
\node[anchor=north west,font=\small\bfseries,text=copper,inner sep=0pt]
 (source) at (2,0 |- labels) [yshift=-3mm] {Common Darboux source: Jacobi $(2,2)$};
\node[anchor=north east,font=\scriptsize,text=ink!75,inner sep=0pt]
 at ($(source.north west)+(150mm,0)$) {In these equations, $\lambda=n(n+3)$};
\node[anchor=north west,font=\footnotesize\itshape,inner sep=0pt]
 (classical) at ($(source.south west)+(8mm,-3mm)$)
 {Classical Jacobi $(1,1)$ branch, $M=N=0$};
\node[anchor=north west,inner sep=0pt]
 (eq2) at ($(classical.south west)-(0,1.5mm)$)
 {$({\color{copper}x^2-1})y''(x)+4xy'(x)=\lambda y(x)$};
\node[anchor=north west,font=\footnotesize\itshape,inner sep=0pt]
 (symmetric) at ($(eq2.south west)-(0,4mm)$)
 {Symmetric Darboux branch, $M=N=1$};
\node[anchor=north west,inner sep=0pt]
 (eq6) at ($(symmetric.south west)-(0,1.5mm)$)
 {$\begin{aligned}
 &({\color{copper}x^6-3x^4+3x^2-1})y^{(6)}(x)
 +24x(x^2-1)^2y^{(5)}(x)\\[5.5pt]
 &\quad+60(x^2-1)(3x^2-1)y^{(4)}(x)
 +480x(x^2-1)y'''(x)\\[5.5pt]
 &\quad+408(x^2-1)y''(x)+192xy'(x)
 =\lambda(\lambda^2-2\lambda+40)y(x).
 \end{aligned}$};
\node[anchor=north west,font=\footnotesize\itshape,inner sep=0pt]
 (asymmetric) at ($(eq6.south west)-(0,4mm)$)
 {Asymmetric Darboux branch, $M=1$, $N=4$};
\node[anchor=north west,inner sep=0pt]
 (eq10) at ($(asymmetric.south west)-(0,1.5mm)$)
 {$\begin{aligned}
 &({\color{copper}x^{10}-5x^8+10x^6-10x^4+5x^2-1})y^{(10)}(x)
 +60x(x^2-1)^4y^{(9)}(x)\\[5.5pt]
 &\quad+20(x^2-1)^3(69x^2-11)y^{(8)}(x)
 +1040x(x^2-1)^2(15x^2-7)y^{(7)}(x)\\[5.5pt]
 &\quad+\frac{20}{3}(x^2-1)(13883x^4-12646x^2+1451)y^{(6)}(x)\\[5.5pt]
 &\quad+160x(x^2-1)(1787x^2-863)y^{(5)}(x)
 +40(x^2-1)(10775x^2-6x-1905)y^{(4)}(x)\\[5.5pt]
 &\quad+160(1735x^3-15x^2-1715x+3)y'''(x)
 +640(98x^2-9x-83)y''(x)\\[5.5pt]
 &\quad+320(19x-9)y'(x)
 =\frac{\lambda(3\lambda^4+64\lambda^2+352\lambda+1360)}{3}y(x).
 \end{aligned}$};
\draw[copper!65,line width=.45pt]
 (2,0 |- classical.west)--(2,0 |- asymmetric.west);
\foreach \branch in {classical,symmetric,asymmetric}
 {\draw[copper!65,line width=.45pt]
  (2,0 |- \branch.west)--(8,0 |- \branch.west);}
\coordinate (rule) at ($(eq10.south west)-(0,3.5mm)$);
\draw[copper!65,line width=.45pt] (2,0 |- rule)--(152,0 |- rule);
\node[anchor=north,font=\footnotesize\itshape,text=ink!80,inner sep=0pt]
 (hint) at (77,0 |- rule) [yshift=-2mm]
 {Factor the highlighted coefficients: the same two structural points remain.};
\node[anchor=north,font=\small,text=copper,inner sep=0pt]
 at ($(hint.south)-(0,1.5mm)$)
 {$(x-1)(x+1),\quad (x-1)^3(x+1)^3,\quad (x-1)^5(x+1)^5$};
\end{tikzpicture}
\endgroup\space
\captionsetup{width=\linewidth,skip=5pt}
\caption{Above: \emph{Chenopodium crusoeanum} (A), a shrub;
\emph{Eryngium bupleuroides} (B), pomponero (carrot family); and
\emph{Ochagavia elegans} (C), ajo dulce (pineapple family),
which forms cushions on cliffs (one shoot shown).
All share Leeuwenberg's model; scales differ.
Drawings from Hall\'e et al.\ \cite[p.~340, Fig.~9]{halle2007}.
Courtesy of the Mus\'eum national d'Histoire naturelle, Paris, and Philippe Danton.
Below: add $M$ times evaluation at $-1$ and $N$ times evaluation
at $1$ to the Jacobi functional with parameters $(1,1)$. The choices
$(M,N)=(0,0),(1,1),(1,4)$ give minimum orders two, six and ten.
Each family is obtained from Jacobi $(2,2)$ by reversing two
endpoint Darboux steps.
Compare the coloured highest coefficients; $y(x)$ is monic of degree $n$.}
\label{fig:architecture}
\end{figure}

$$\mathbf w_{M,N}(f(x))=\mathbf j(f(x))+Mf(-1)+Nf(1),\quad M,N\ge0.$$
For $(M,N)=(0,0),(1,1),(1,4)$ the minimum orders are now $2,6,10$.

Multiplication of the input by $1-x^2$ gives
$$\mathbf w_{M,N}\bigl((1-x^2)f(x)\bigr)
=\mathbf j\bigl((1-x^2)f(x)\bigr)=\mathbf k(f(x)).$$
The common functional $\mathbf k$ applies $\mathbf l$ after
multiplication by $(1-x^2)^2$. Its polynomials are Jacobi $(2,2)$.
Choosing $M,N$ when we reverse the two steps gives $\mathbf w_{M,N}$.
\FloatBarrier
With $M=N=0$, this leaves the starting functional $\mathbf j$ unchanged.
Each equation in the figure has the lowest possible order for its family
\cite[p.~30]{koekoek2000}.%
\footnote{The order is even \cite[p.~717]{krall1938}. Suppose the order is at most $r$,
with $r=4$ for $(M,N)=(1,1)$ and $r=8$ for $(1,4)$. Subtract the constant
term. As in Bochner's argument, the equations in degrees $1$ to $r$
determine the coefficients from $\lambda_1,\ldots,\lambda_r$. In each
higher degree the leading term gives the eigenvalue. Equating the
remaining coefficients through degrees $6$ and $9$, respectively, gives
homogeneous systems of ranks $4$ and $8$. Only the scalar equation
survives.}

In each equation in the figure, factor the coloured coefficient.
The zeros stay at $-1$ and $1$. The number of times each factor occurs
grows with the order, and the other terms show how the equation changes.

\section{Two ways to recognise the origin}
Suppose an orthogonal family has a polynomial of every degree,
nonzero square evaluations, and one fixed differential equation of
positive order. The classification in our joint work with Boris Shapiro
\cite[p.~7, Theorem~2.1]{castilloshapiro} gives two ways to recognise its classical origin.

Given the polynomials, divide each by its leading coefficient to make
it monic. In the recurrence~\eqref{eq:neighbour}, read off $c_n$, the
coefficient of $P_{n-1}(x)$. Its behaviour as $n$ increases gives the first test.

Given the equation, expand any derivatives of products and put it in
the form~\eqref{eq:krall}, with fixed polynomial coefficients and
$\lambda_n y(x)$ on the right. Cancel any factor introduced by
multiplying the whole equation. Multiplying the Hermite equation by
$x$, for instance, introduces a spurious zero in the highest
coefficient. Dividing by the highest coefficient itself would hide
the zeros we seek.

Read the highest derivative actually present. Krall proved that its
order is even, say $2m$, so $m$ is half that order
\cite[p.~717, Theorem~3]{krall1938}, \cite[p.~228, Corollary~XIII.2.3]{amkrall2002}.
The classification gives its coefficient in the form
\refstepcounter{equation}\label{eq:principal}
$$a_{2m}(x)=c\sigma(x)^m,\quad c\ne0.\eqno(\theequation)$$
Here $c$ is a nonzero constant and $\sigma(x)$ is a polynomial of
degree at most two. We may absorb a nonzero scalar factor into $c$
and use one fixed invertible change of scale and origin, possibly
complex, to put $\sigma(x)$ into one of the forms $1$, $x$, $1-x^2$ or $x^2$.

In the original equation this power may be expanded and its zeros
may lie anywhere. Factor the coefficient and count how many times
each factor occurs. This is the zero's multiplicity. A change of
scale or origin preserves those counts. Table~\ref{tab:architecture}
gives the two tests.

\begin{table}[!ht]
\centering
\captionsetup{font=small,skip=6pt}
\arrayrulecolor{copper}
\begin{tabular}{@{}lcp{6.7cm}@{}}
\textcolor{copper}{Architecture} & \textcolor{copper}{Recurrence test} & \textcolor{copper}{Zeros of $a_{2m}(x)$}\\[7pt]
\hline
Hermite & $c_n/n$ & none\\[7pt]
Laguerre & $c_n/n^2$ & one, of multiplicity $m$\\[7pt]
Jacobi & $c_n$ & two distinct zeros of multiplicity $m$\\[7pt]
Bessel & $n^2c_n$ & one, of multiplicity $2m$\\[7pt]
\hline
\end{tabular}
\arrayrulecolor{ink}
\caption{Tests for a monic orthogonal family in every degree with one fixed
equation of the form~\eqref{eq:krall}. Use $c_n$ from~\eqref{eq:neighbour}
and choose the row whose middle quantity tends to a finite nonzero
number as $n$ grows.
Count complex zeros as above. Here $2m$ is the actual order, which need
not be minimal. Permitted Darboux steps preserve both tests
\cite[p.~7, (2.2), and pp.~13--20, Lemmas~3.4--3.5 and Table~1]{castilloshapiro}.}
\label{tab:architecture}
\end{table}
\endgroup

For the recurrence test, return to the Legendre example
$\mathbf v_{M,N}$ in~\eqref{eq:endpoint}. Its monic polynomials $F_n(x)$
satisfy~\eqref{eq:neighbour}, with $c_n$ multiplying $F_{n-1}(x)$.
The ratio of consecutive square evaluations gives
\refstepcounter{equation}\label{eq:endpoint-cn}
$$\begin{aligned}
c_n&=\frac{n^2}{4n^2-1}\frac{T_{n-1}T_{n+1}}{T_n^2},\quad n=1,2,\ldots,\\[7pt]
T_n&=1+\frac{M+N}{2}n^2+\frac{MN}{4}(n^4-n^2),\quad n=0,1,2,\ldots.
\end{aligned}\eqno(\theequation)$$
For positive $M,N$ this is Gr\"unbaum and Haine's formula with
$R=2/M$ and $S=2/N$ \cite[p.~152, (25)]{grunbaumhaine}. The formula extends by
continuity to zero endpoint coefficients. Indeed, the linear equations
that determine each monic polynomial depend continuously on $M,N$ and
remain uniquely solvable there, since the functional is positive on squares.

For fixed $M,N\ge0$, $T_n$ is positive at every nonnegative integer.
The polynomials $T_{n-1}$, $T_n$ and $T_{n+1}$ have the same leading
term, so both ratios $T_{n\pm1}/T_n$ tend to one. Thus $c_n$ tends
to $1/4$ for every choice of endpoint coefficients in this example, as in the Jacobi
row of Table~\ref{tab:architecture}.

Now suppose an equation of order $100$ is given, with the same
guarantee that it serves a whole orthogonal family. Its coefficients
may look quite unrecognisable. After putting it in the form
\eqref{eq:krall}, we factor the polynomial multiplying $y^{(100)}(x)$
and find
$$a_{100}(x)=(x^2-6x+5)^{50}=(x-1)^{50}(x-5)^{50}.$$
Here $m=50$: there are two distinct zeros, each of multiplicity fifty.
The test identifies a Jacobi origin before we find a single
polynomial solution.

One equation with this highest coefficient can be built explicitly.
Move the endpoints in the
fourth-order example for $\mathbf v_{1,1}$ from $-1,1$ to $1,5$,
then repeat its differential instruction twenty-five times.
The shifted family satisfies the resulting equation. The same
two zeros mark its Jacobi origin at orders four and one hundred.

After a suitable change of scale and origin, and up to a nonzero constant factor, the
other signatures at order $100$ are $1$ for the Hermite family,
$x^{50}$ for the Laguerre family and $x^{100}$ for the Bessel family.
A matching coefficient alone does not prove that a whole orthogonal
family exists: the guarantee remains essential.

A single polynomial cannot replace the whole sequence: $x^2-1/2$
belongs both to the Hermite family and to a rescaled Legendre family. What we
recognise is the classical architectural type, rather than all its
parameters or a unique history of transformations.

\section{When a neighbour disappears}
What happens if the preceding polynomial sometimes drops out of the
neighbour rule~\eqref{eq:neighbour}? In joint work with Boris Shapiro
\cite[p.~29, Theorem~4.1]{castilloshapiro}, we allow its coefficient $c_n$
to be zero. The sequence may also start at any degree, provided there is
one monic polynomial of that degree and of every higher degree. All must
satisfy the same differential equation~\eqref{eq:krall} of positive order.
When the lowest degrees are missing, we cannot use them to deduce that
the coefficients $a_0(x),\ldots,a_r(x)$ are polynomials, so we assume
this from the outset. The neighbour rule applies as soon as all three
polynomials are available.

For an example, take $\alpha=-j$ in the Laguerre equation, where
$j=1,2,\ldots$, and write $\widetilde L_n(x)$ for its monic solution of
degree $n$. Routh's recurrence gives $c_n=n(n-j)$, so the term with the
preceding polynomial drops out precisely at $n=j$
\cite[p.~261, Art.~28]{routh}. In our notation Routh assumed
$\alpha>-1$ for his integral orthogonality. His recurrence still holds
at $\alpha=-j$.
For $j=1$ the first three polynomials are $\widetilde L_0(x)=1$,
$\widetilde L_1(x)=x$ and $\widetilde L_2(x)=x^2-2x$. Thus
$$x\widetilde L_1(x)=\widetilde L_2(x)+2\widetilde L_1(x).$$
The constant polynomial is still in the sequence, but this step does not use it.

More generally, when $c_j=0$, the recurrence~\eqref{eq:neighbour} gives
$$P_{j+1}(x)=(x-b_j)P_j(x).$$
At this step we can still go forwards, but we can no longer work back
to $P_{j-1}(x)$. The next step combines two multiples of $P_j(x)$,
so the factor passes to $P_{j+2}(x)$ and in the same way to every
higher degree. In the Laguerre example that factor is $x^j$. It stays
even though the predecessor returns at the very next step, since $c_{j+1}=j+1$.

Routh's Jacobi examples bring one more question: which polynomial
should we choose when the equation allows more than one in the same degree? Earlier we used
regular pairs such as $(0,0)$ for Legendre. Routh considered the pairs
$(\alpha,\beta)=(-2,-2)$ and $(-3,-3)$, both outside the regular range
\cite[pp.~255--256, note to Art.~18]{routh}. For $(-2,-2)$ he gave
$x$ and $x^2+1$ as solutions with the same number $\lambda_n$ in the
differential equation. For either pair, any two degrees with the same
number have opposite parity. We can therefore pick out one monic
solution $\widetilde J_n(x)$ in each degree by taking only even powers
when $n$ is even and only odd powers when $n$ is odd.

For $(-2,-2)$ the cubic chosen this way is $\widetilde J_3(x)=x^3-3x$,
and $x\widetilde J_2(x)=\widetilde J_3(x)+4\widetilde J_1(x)$. The cubic
$\widetilde J_3(x)+1$ solves the same differential equation. If we use it, we
must subtract $1$ again to express $x\widetilde J_2(x)$, and the
constant polynomial is two degrees away. Keeping the even and odd
choices gives the neighbour rule for both pairs. Multiplication by $x$
changes parity, so the middle term is absent. For the first pair $c_4=0$,
and for the second $c_6=0$, so the predecessor also drops out at these steps:
$$\begin{aligned}
(-2,-2):\quad &\widetilde J_4(x)=(x^2-1)^2,\quad \widetilde J_5(x)=x\widetilde J_4(x),\\[7pt]
(-3,-3):\quad &\widetilde J_6(x)=(x^2-1)^3,\quad \widetilde J_7(x)=x\widetilde J_6(x).
\end{aligned}$$

Bochner stated his Laguerre formula for parameters other than negative
integers and left the two symmetric Jacobi cases aside
\cite[pp.~734, 736]{bochner}. His formula does cover another pair
outside the regular range, $(-1,0)$, once we reflect $x$ to $-x$ to
interchange the parameters \cite[p.~736]{bochner}.
This pair also fits Routh's equation \cite[pp.~252--253, 255]{routh}.
Its monic solutions begin with $1$, $x-1$ and $(x-1)(x+1/3)$.
Since $x(x-1)=(x-1)(x+1/3)-(x-1)/3$, the constant predecessor
again drops out in degree one. For this pair $\lambda_n=-n^2$, so different
degrees give different eigenvalues.

Return now to the case in which two degrees give the same eigenvalue.
In Routh's two symmetric examples, parity settled the choice of polynomial.
How do we choose when symmetry offers no guide?
A suitable choice of solutions preserves the neighbour rule even when
eigenvalues coincide. This is the conclusion needed for what follows;
the calculation in the footnote can be revisited later.

We can slightly change the coefficient of $xy'(x)$ to separate the
coincident eigenvalues. The monic solutions then obey the neighbour
rule. As the change tends to zero, they approach definite solutions
of the original equation, and the neighbour rule survives the limit.%
\footnote{Let $f$, the coefficient of $xy'(x)$ in Routh's equation, change by a
small amount $t$. The eigenvalue in degree $n$ moves by $nt$. This
separates the eigenvalues, so the neighbour rule applies. What happens
as $t$ tends to zero? Work down from the leading coefficient. To find the
coefficient of $x^k$, compare terms of degree $k$ and divide by the
difference between the eigenvalues in degrees $n$ and $k$. At $t=0$ the
eigenvalue in degree $n$ can coincide with that of at most one lower
degree, since the eigenvalue is a nonconstant quadratic or linear
polynomial in the degree.
For that $k$ the divisor is $(n-k)t$. The numerator $N(t)$ is differentiable, since all earlier
divisors stay nonzero. The original equation has a solution of degree $n$,
so $N(0)=0$. The quotient therefore tends to $N'(0)/(n-k)$.
Comparing the coefficients of $x^n$ and $x^{n-1}$ in~\eqref{eq:neighbour}
gives limits for $b_n$ and $c_n$ too. The limiting polynomials obey
the same neighbour rule.}

The Laguerre and Jacobi examples above have a polynomial of every degree,
as Bochner requires. A zero predecessor coefficient puts them outside
Krall's original question. From the degree where that coefficient
vanishes onwards, we can divide out the common factor. The degree falls
by the degree of that factor, so we relabel the quotients from degree zero.
In the Laguerre
example, division by $x^j$ gives the monic Laguerre polynomials with
parameter $j$. In the two symmetric Jacobi examples, division by the
factors displayed above gives the monic Jacobi polynomials with
parameters $(2,2)$ and $(3,3)$, respectively. For $(-1,0)$, division
by $x-1$ gives the Jacobi polynomials with parameters $(1,0)$.
All these quotients belong to regular families.

What if the predecessor disappears again and again? If $c_n$ vanishes
infinitely often, the classification gives shifted
powers $P_n(x)=(x-b)^n$ for a fixed $b$ in all large degrees. Bochner
already lists the powers \cite[pp.~733--734]{bochner}. If $c_n$ is
eventually nonzero, both tests in Table~\ref{tab:architecture}
still apply \cite[pp.~29--30, 32]{castilloshapiro}. If $c_j$ is the last
zero, dividing out $P_j(x)$ shifts the recurrence indices and preserves
the coefficient of the highest derivative. Up to scale and origin, the four classical
types and the permitted finite Darboux constructions from Laguerre or Jacobi
account for all large degrees.

Three Hermite polynomials are enough to see Routh's
neighbour rule at work. Bochner reduced the equations of
order two with a polynomial solution in every degree to a short
list of normal forms. Harry Krall asked what higher derivatives
could bring if the polynomials remained orthogonal. How many
derivatives, then, would it take to reach a fifth origin?
Horozov, Shapiro and Tater conjectured that the same four origins
suffice at every finite order. Every nonclassical family, they
proposed, arises by finitely many Darboux steps in the recurrence,
starting from a Laguerre family with a positive integer parameter
or a Jacobi family with at least one such parameter.
The Hermite and Bessel families were to remain classical,
however high the order. With a nonzero predecessor coefficient in every
positive degree, the four classical origins suffice. Allowing that
coefficient to vanish admits the shifted powers as a fifth origin.
The conjecture is true \cite{castilloshapiro}.

\section{Acknowledgements}
The author thanks Sarah Anderson, Librarian of the Ward Library at
Peterhouse, Cambridge, for sharing her account of the Routh family papers
and for her help in seeking the Governing Body's permission to reproduce
Hubert von Herkomer's portrait of Edward John Routh. He thanks Norie Guthrie, Archivist and Special Collections Librarian at
the Woodson Research Center, Rice University, for locating Bochner's portrait
and providing the image reproduced here, copied directly from the original print. He is grateful to Amy Lucadamo, College Archivist at Gettysburg
College, for her kindness in sharing Krall's portrait. He also thanks Emmanuel C\^otez, responsible for periodicals at
the Scientific Publications Department of the Mus\'eum national
d'Histoire naturelle, Paris, for confirming that the Mus\'eum has
no objection to reuse with attribution and for facilitating contact
with Philippe Danton, co-author of the source article \cite{halle2007}.
The botanical drawings reproduced in Figure~\ref{fig:architecture}
are panels A--C of Figure~9 (p.~340) of that article.

\section{Funding declaration}
The author was partially supported by the Centro de Matemática da Universidade do Porto (CMUP), a member of LASI. CMUP is financed by national funds through FCT – Fundação para a Ciência e a Tecnologia, I.P., under project UID/00144/2025 (https://doi.org/10.54499/UID/00144/2025). He also received funding from FCT through the project Exploring the Foundations: Conjectures and Challenges in Special Functions and Orthogonal Polynomials (2024.08743.CEECIND).

\section{Use of artificial intelligence}
The author used AI to help refine the English wording of selected passages
and to give Figure~\ref{fig:legendre-bessel} its present appearance; his own version was
considerably less attractive. The author takes responsibility for the final
text and its mathematical content.

\vspace{6pt}
\noindent\small
Centre for Mathematics, University of Porto, Rua do Campo Alegre 687,\\
4169-007 Porto, Portugal\\
\href{mailto:math@keniercastillo.com}{math@keniercastillo.com}
\end{document}